\documentclass[11pt,a4paper,reqno]{amsart}
\usepackage[T1]{fontenc}
\usepackage[english]{babel}
\usepackage{lmodern}
\usepackage{amsmath,amssymb,amsthm,mathtools}
\usepackage[hmargin=19mm,vmargin=19.5mm,footskip=27pt]{geometry}
\usepackage{microtype}
\usepackage[unicode,colorlinks=true,allcolors=blue]{hyperref}
\hypersetup{
  pdftitle={The Strong Parafree Conjecture and the Baumslag\textendash{}Mikhailov Problem},
  pdfauthor={Artur Tursunbaev and Egor Ignatev}
}
\makeatletter
\def\@settitle{\begin{center}\normalfont\large\bfseries\@title\end{center}}
\makeatother
\numberwithin{equation}{section}
\newtheorem{theorem}{Theorem}[section]
\newtheorem*{kourovka}{Problem~17.90 of the Kourovka Notebook}
\newtheorem{lemma}[theorem]{Lemma}
\newtheorem{corollary}[theorem]{Corollary}
\newcommand{\Z}{\mathbb Z}
\newcommand{\Q}{\mathbb Q}
\newcommand{\df}{\coloneqq}
\newcommand{\ab}{\mathrm{ab}}
\newcommand{\cd}{\operatorname{cd}}
\newcommand{\D}{\mathcal D}
\newcommand{\N}{\mathcal N}
\newcommand{\la}{\langle}
\newcommand{\ra}{\rangle}
\newcommand{\xx}{\mathbf{x}}
\newcommand{\yy}{\mathbf{y}}
\newcommand{\rk}{\operatorname{rk}}
\newcommand{\supp}{\operatorname{supp}}
\newcommand{\Res}{\operatorname{Res}}
\newcommand{\ord}{\operatorname{ord}}
\newcommand{\wt}{\operatorname{wt}}
\newcommand{\eps}{\varepsilon}
\newcommand{\arx}[1]{\href{https://arxiv.org/abs/#1}{arXiv:#1}}
\title{The Strong Parafree Conjecture and the Baumslag--Mikhailov Problem}

\author{Artur Tursunbaev}
\address{St.~Petersburg State University, Universitetskii pr.~28, St.~Petersburg 198504, Russia}
\email{\href{mailto:tursunbaev.art@gmail.com}{tursunbaev.art@gmail.com}}

\author{Egor Ignatev}
\address{St.~Petersburg State University, Universitetskii pr.~28, St.~Petersburg 198504, Russia}
\email{\href{mailto:ignatevgeorge@gmail.com}{ignatevgeorge@gmail.com}}
\urladdr{\href{https://www.tiktok.com/@egorignatev8}{https://www.tiktok.com/@egorignatev8}}

\date{}
\subjclass[2020]{Primary 20J05, 20F14;\newline
\hspace*{\parindent}Secondary 20E05, 20E26, 20F05, 20F12}

\begin{document}

\begin{abstract}
We prove the strong form of Baumslag's parafree conjecture.
Every finitely generated parafree group $G$ satisfies
$H_2(G;\Z)=0$ and $\cd_{\Z}G\le2$. This includes the weak form and answers Problem~17.90 of the Kourovka Notebook.
If $G$ is nontrivial, then for each prime $p$ it has a normal subgroup
of $p$-power index admitting an epimorphism onto the infinite cyclic
group with free kernel.
We also resolve a problem of Baumslag and Mikhailov by proving that
every one-relator group defined by a Hall basic commutator is
residually torsion-free nilpotent.
\end{abstract}

\maketitle
\setlength{\parindent}{1.8em}
\setlength{\parskip}{4pt plus 0.6pt minus 0.5pt}

\section{Introduction}

Let $G$ be a group. We write $H_i(G)\df H_i(G;\Z)$ and put
\[
 \gamma_1(G)\df G,\qquad \gamma_{n+1}(G)\df[\gamma_n(G),G],\qquad
 \gamma_\omega(G)\df\bigcap_{n\ge1}\gamma_n(G).
\]
The group $G$ is called \emph{parafree of rank $r$} if
$\gamma_\omega(G)=1$ and, for a free group $F_r$ of rank $r$,
\[
                 G/\gamma_n(G)\cong F_r/\gamma_n(F_r)
                 \qquad(n\ge1).
\]

In 1967, Baumslag~\cite{Bau67} constructed nonfree parafree groups,
hoping to find among them a group of cohomological dimension
one~\cite[\S\,1]{IMZ}. The Stallings--Swan theorem ruled this out.
Which homological properties of free groups do parafree groups share?

One of Baumslag's questions~\cite[p.~23]{Bau} was recorded by
Mikhailov in the Kourovka Notebook~\cite{Kour}.

\begin{kourovka}[Baumslag]
Is $H_2(G)=0$ for every finitely generated parafree group $G$?
\end{kourovka}

For such a group $G$, the five-term exact sequence gives
\[
  H_2(G)\xrightarrow{\,0\,} H_2(G/\gamma_n(G))
  \xrightarrow{\ \sim\ }\gamma_n(G)/\gamma_{n+1}(G)\qquad(n\ge2).
\]
Indeed, the transgression is surjective and, by Hopf's formula, its
domain and codomain are free abelian of the same finite rank.

The assertion $H_2(G)=0$ is the original, or weak, form of the parafree
conjecture. The strong form, recorded by Cochran~\cite{Cochran} in 1987,
also asserts that $\cd_{\Z}G\le2$. Finite generation is essential.
Ivanov, Mikhailov and Zaikovskii~\cite[\S\,1]{IMZ} proved that there
exists a countable parafree group with nonzero second integral homology.
Roman Mikhailov~\cite{IM26} disproved the analogues of the
parafree conjecture for Lie rings and augmented associative algebras.

\begin{theorem}\label{para}
Let $G$ be a finitely generated parafree group. Then
\[
                     H_2(G)=0,\qquad \cd_{\Z}G\le2.
\]
If $G\ne1$, then for every prime $p$ there exist $W\trianglelefteq G$
and an epimorphism $\chi\colon W\twoheadrightarrow\Z$ such that
$[G:W]$ is a power of $p$ and $\ker\chi$ is free.
\end{theorem}

The first assertion answers Problem~17.90. If $G$ is nonfree, then
$\cd_{\Z}G=2$ by the Stallings--Swan theorem. By the criterion of Fisher and S\'anchez-Peralta
\cite[Corollary~4.9]{FSP}, every finitely generated parafree group
is coherent and hence finitely presented.

\newpage
\setlength{\parskip}{2.4pt plus 0.5pt minus 0.5pt}
\setlength{\abovedisplayskip}{5pt plus 1.5pt minus 1pt}
\setlength{\belowdisplayskip}{5pt plus 1.5pt minus 1pt}
\setlength{\abovedisplayshortskip}{2pt plus 1pt}
\setlength{\belowdisplayshortskip}{3pt plus 1pt minus 1pt}
In 2006, Mikhailov and Passi~\cite[p.~105]{MPHall} observed that the weak
conjecture is equivalent to absolute residual nilpotence of finitely
generated parafree groups. That is, if $E/A$ is finitely generated and
parafree, then $[A,{}_cE]=1$ for some $c\ge1$ implies $\gamma_\omega(E)=1$.
Here $[A,{}_0E]=A$ and $[A,{}_{i+1}E]=[[A,{}_iE],E]$.
We give a direct deduction in \S\,\ref{consec}.

In the same note they asked whether every group defined by a
single basic commutator is residually nilpotent.
In 2014, Baumslag and Mikhailov~\cite[pp.~621, 639]{BaumMikh} proved
residual torsion-free nilpotence for several families, including the
hydra groups, and asked whether it holds for every such commutator.

\begin{theorem}\label{hall}
Let $b$ be a Hall basic commutator on a free basis $X$ and put
\[
             G_m\df\la X\mid b^m=1\ra\qquad(m\ge1).
\]
For every prime $p$ and $e\ge0$, $G_{p^e}$ is residually $p$.
Also, $G_1$ is residually torsion-free nilpotent.
\end{theorem}

Write $Q_m=G_m/\gamma_\omega(G_m)$. Thus $Q_{p^e}=G_{p^e}$ for all $e\ge0$.

\begin{corollary}\label{criterion}
A finitely generated subgroup $H$ of $Q_m$ is parafree if and only if
$H_{\ab}$ is torsion-free and $H_2(H)=0$.
If $m>1$ and $H$ is parafree, then for some prime $p\mid m$ the natural
map $Q_m\to G_{p^{v_p(m)}}$ is injective on $H$.
\end{corollary}

For a fixed prime $p$ put $k\df\mathbb F_p$ and
\[
             P_0(B)\df B,\qquad P_{i+1}(B)\df P_i(B)^p[P_i(B),P_i(B)] .
\]
For finitely generated $B$, the $P_i(B)$ are characteristic of $p$-power
index and $\bigcap_iP_i(B)=1$ if and only if $B$ is residually $p$.
We use $B/P_i(B)$ in \S\,\ref{hallsec} to separate reduced HNN words
and in \S\,\ref{foxsec} to control Fox derivatives without assuming
finite presentability.

\section{Groups defined by a basic commutator}\label{hallsec}

\begin{lemma}\label{hnn}
Let $B$ be finitely generated and residually $p$, $r\colon B\to A$ a
retraction and $\varphi\colon A\to B$ a homomorphism. If $\sigma=r\varphi\in\operatorname{Aut} A$
acts unipotently on $H_1(A;k)$, then
\[
 E=\la B,t\mid t^{-1}at=\varphi(a)\ (a\in A)\ra
 \quad\text{is residually }p.
\]
\end{lemma}

\begin{proof}
For $B$ a finite $p$-group, $\sigma$ has $p$-power order since $\ker(\operatorname{Aut} A\to\operatorname{GL}(H_1(A;k)))$
is a $p$-group. Write $K=\ker r$, $B=AK$. Left translations $L_b$
and the permutation $S(au)=\varphi(a)u$ commute with right
multiplication by $K$ and induce $L_{r(b)}$ and $\sigma$ on $B/K\cong A$.
They lie in the finite $p$-group
\[
 au\longmapsto\tau(a)f(a)u,\qquad
 a\in A,\quad u\in K,\quad \tau\in L(A)\rtimes\la\sigma\ra,\quad f\colon A\to K .
\]
Since $SL_aS^{-1}=L_{\varphi(a)}$, we have
$\pi\colon E\twoheadrightarrow Q=\la L(B),S\ra$,
$\pi(b)=L_b$, $\pi(t)=\bar t=S^{-1}$.

Identify $B$ with $\pi(B)$. Using the multiplication table of $B$,
choose Schreier representatives $s_q$ with $s_{qb}=s_qb$ in $E$.
Start with $B$ and adjoin each new coset $q\bar t^{\pm1}B$ by appending
$t^{\pm1}$ and then letters of $B$. Reidemeister--Schreier rewriting
gives generators $z_q=s_qt s_{q\bar t}^{-1}$ of $L=\ker\pi$
with relations $z_{qa}=z_q$ for $a\in A$ and $z_q=1$ for the
transversal generators. Hence $L$ is free and the $P_i(L)$ are
normal in $E$ of $p$-power index with trivial intersection.

For general $B$, put $r_A=r$ and $r_{\varphi(A)}=\varphi\sigma^{-1}r$.
For either retract $D$,
\[
 D\cap P_i(B)=P_i(D),\qquad
 b\in DP_i(B)\ \Longleftrightarrow\ b\,r_D(b)^{-1}\in P_i(B).
\]
Hence $\varphi$ induces an isomorphism between the images of the
associated subgroups in $B/P_i(B)$. Since $\bigcap_i DP_i(B)=D$,
every reduced word involving $t$ remains reduced for $i\gg0$.
Apply Britton's lemma and the finite case.
\end{proof}

\begin{proof}[Proof of Theorem~\ref{hall}]
Write $[u,v]=u^{-1}v^{-1}uv$. By retraction we may assume $X$ finite.
Fix $m=p^e$. We induct on the weight of $b$, allowing any formal
commutator whose subexpressions admit a total order satisfying
\[
 [u,v]>u>v,\qquad u=[u_1,u_2]\ \Longrightarrow\ u_2\le v.
\]
For $b\in X$, adjoin free generators to the cyclic group of order $m$
by Lemma~\ref{hnn} with $A=1$.

If $\wt(b)>1$, the least subexpression $t$ is a letter occurring only on the right.
If $[u,t]$ occurs with $u=[u_1,u_2]$, then $u_2=t$.
Thus all brackets ending in $t$ are iterates
$E_{y,j+1}=[E_{y,j},t]$, $E_{y,0}=y\ne t$.
Replace each maximal occurrence of $E_{y,j}$ by $a_{y,j}$.
The resulting $b'$ has smaller weight and inherits both order conditions
by expansion. Indeed, expanded letters of positive index end in $t$,
whereas expanded brackets do not, so expansion is injective.

Let $h\ge1$ be the largest index in $b'$. By induction
\[
 B=\la a_{y,j}\ (y\in X\setminus\{t\},\ 0\le j\le h)\mid (b')^m=1\ra
\]
is residually $p$. Setting $a_{y,h}=1$ sends $b'$ to $1$ and defines a
retraction $r$ onto the free subgroup $A=\la a_{y,j}\ (j<h)\ra$.
With $\varphi(a_{y,j})=a_{y,j}a_{y,j+1}$, the composite $r\varphi$ is
a triangular automorphism inducing a unipotent map on $H_1(A;k)$.
The HNN relations $a_{y,j+1}=[a_{y,j},t]$ identify the extension
in Lemma~\ref{hnn} with $G_m$ by elimination.

For $m=1$ we obtain residual nilpotence. Since the initial form of $b$
is a Hall basis element, Labute's theorem~\cite{Labute}
(see also~\cite[\S\,4.5]{BaumMikh}) gives free abelian lower central
factors. Hence $G_1/\gamma_n(G_1)$ is torsion-free for every $n$.
\end{proof}

For the augmentation ideal $\Delta$ of $\Z[B]$ put
$D_n(B)=B\cap(1+\Delta^n)$ and $D_\omega(B)=\bigcap_{n\ge1}D_n(B)$.

\begin{corollary}\label{residual}
For $m>1$, let $m_p=p^{v_p(m)}$ and $\pi_p\colon G_m\twoheadrightarrow G_{m_p}$
for each prime $p\mid m$. Then
\[
 D_\omega(G_m)=\gamma_\omega(G_m)=\bigcap_{p\mid m}\ker\pi_p.
\]
If $|X|\ge2$, then $G_m$ is residually nilpotent precisely when
$m=1$ or $m$ is a prime power.
\end{corollary}

\begin{proof}
Put $K=\bigcap_{p\mid m}\ker\pi_p$.
In any nilpotent quotient the image of
$\ker\pi_p=\la b^{m_p}\ra^{G_m}$ consists of torsion elements
whose orders divide powers of $m/m_p$.
Thus $K\le\gamma_\omega(G_m)\le D_\omega(G_m)$.
Conversely, $D_\omega(G_{m_p})=1$ by Theorem~\ref{hall} and
nilpotence of the augmentation ideal of a finite $p$-group over $k$.
Hence $D_\omega(G_m)\le K$. For $D_\omega=\gamma_\omega$ in general, see~\cite[Theorem~1.1]{Plotkin}.

For necessity we adapt Moldavanskii's argument~\cite[\S\,4]{Mold}.
Assume $|X|\ge2$. For $d=\wt(b)$, the image of $b$ in
$F(X)/\gamma_{d+1}(F(X))$ is central of infinite order, so $\ord_{G_m}(b)=m$.
The HNN presentation above holds for all $m$, with $b$ in the base
and free associated subgroups. For a letter $b$ take $t\in X\setminus\{b\}$ and
trivial associated subgroups. For distinct primes $p,q\mid m$,
\[
  1\ne [b^{m/p},t^{-1}b^{m/q}t]\in K .
\]
Both powers lie outside the associated subgroups by their orders,
so Britton's lemma applies. Each $\pi_r$ kills at least one of them.
\end{proof}

\begin{corollary}\label{expbound}
Let $d=\wt(b)$ and $\ell(j)=\operatorname{lcm}(1,\ldots,j)$. Then
\[
 \exp\bigl(D_n(G_m)/\gamma_n(G_m)\bigr)
 \mid \gcd\!\left(\ell(n-2),m^{\lfloor(n-1)/d\rfloor}\right)
 \qquad(m\ge1,\ n\ge3).
\]
In particular $D_n(G_1)=\gamma_n(G_1)$ for every $n$.
\end{corollary}

\begin{proof}
By~\cite{GK92} and~\cite[Theorem~1.2]{Plotkin} the quotient is abelian
of exponent dividing $\ell(n-2)$. It vanishes for $m=1$ since
$G_1/\gamma_n(G_1)$ is torsion-free. The cases $n\le2$ are clear.

Put $Q=G_m/\gamma_n(G_m)$, $T=\la b\ra^Q$, $c=\lfloor(n-1)/d\rfloor$.
Since $Q/T\cong G_1/\gamma_n(G_1)$, we have $D_n(G_m)/\gamma_n(G_m)\le T$.
Moreover,
\[
 \gamma_{c+1}(T)\le\gamma_{(c+1)d}(Q)=1,\qquad
 T_{\ab}^{\otimes i}\twoheadrightarrow\gamma_i(T)/\gamma_{i+1}(T)
 \quad(i\ge1).
\]
Hence $\exp(T_{\ab})\mid m$ implies $\exp(T)\mid m^c$.
\end{proof}

\section{Fox derivatives in subgroups of finite index}\label{foxsec}

Let $G$ be as in Theorem~\ref{para}, with $r\ge2$. Lift a basis of
$G_{\ab}$ to $X=(u_1,\ldots,u_r)$ and put $F=F(X)$.
The induced maps $F/\gamma_n(F)\to G/\gamma_n(G)$ are
surjective, hence isomorphisms by Hopficity.
Thus $F\le G$ and $G$ is residually $p$.
Every homomorphism from $F$ to a finite $p$-group factors through
some $F/\gamma_n(F)$ and extends uniquely to $G$.

Put $W_i=P_i(G)$ and $F_i=P_i(F)$. Since $P_j(P_i(B))=P_{i+j}(B)$,
\[
 F/F_i\cong G/W_i,\qquad F_i=F\cap W_i,\qquad
 F_i/P_j(F_i)\cong W_i/P_j(W_i)
\]
via inclusion. Thus $(F_i)_{\ab}/p^j\cong(W_i)_{\ab}/p^j$ for all $j$,
so $(W_i)_{\ab}$ has no $p$-torsion. By Schreier's formula,
\begin{equation}\label{sch}
 \dim_k H_1(W_i;k)=\dim_\Q H_1(W_i;\Q)=\rk F_i=1+[G:W_i](r-1).
\end{equation}
Set $K_0=G$ and $K_{i+1}=\ker(W_i\to H_1(W_i;\Q))\le W_{i+1}$.
These are RFRS chains~\cite[Theorem~6.3]{OS}, since $K_i/K_{i+1}$
and $W_i/K_i$ embed in the free abelian groups $W_i/K_{i+1}$ and,
for $i>0$, $W_{i-1}/K_i$, respectively.

\begin{lemma}\label{crossed}
Let $W_i$ act on a finite-dimensional $k$-space $M$ through a finite
$p$-group $Q$. Every map from a free basis of $F_i$ to $M$ extends
uniquely to a crossed homomorphism $\delta\colon W_i\to M$,
$\delta(uv)=\delta(u)+u\delta(v)$.
\end{lemma}

\begin{proof}
For the given $\rho\colon W_i\to Q$, send each basis element $u$ to
$(\delta(u),\rho(u))\in M\rtimes Q$. The target is a finite $p$-group,
so this extends uniquely to $W_i$ with second component $\rho$.
\end{proof}

Fox derivatives are evaluated in the indicated group algebra and
written as rows, with $\partial(uv)=\partial u+u\partial v$.
The Novikov ring $\N_\xi(W)$, $\xi\colon W\to\Z$, consists of formal
sums on $W$ over $k$ with finite support in each $\{\xi\le c\}$.

\begin{lemma}\label{fox}
Some $W=W_m$ admits a generating tuple $(\xx,\yy)$ and
a character $\chi\colon W\to\Z$ with
\[
 \xx=(t,x_1,\ldots,x_{a-1}),\quad \yy=(y_1,\ldots,y_b),\quad
 \chi(t)=1,\quad \chi(x_j)=\chi(y_i)=0,
\]
where $\xx$ freely generates $F_m$. There are $b$ relators with Fox
matrix $(V\ U)$ such that in each $\N_{\pm\chi}(W)$, $U$ is invertible and
every relator with Fox row $(v_{\xx},v_{\yy})$ satisfies
\begin{equation}\label{identity}
                 v_{\xx}=v_{\yy}U^{-1}V.
\end{equation}
\end{lemma}

\begin{proof}
Complete $X$ to a generating tuple $(X,Y)$, $|Y|=s$. For $s=0$ take
$W=G$, $\xx=X$, $b=0$. Otherwise choose relators $R_1,\ldots,R_s$
with $\eps(U_0)=I_s$, where $U_0=(\partial_yR_i)_{i,y}$ and $\eps$
is the augmentation. This is possible since $X$ maps to a basis of
$G_{\ab}$. As $G$ is residually torsion-free nilpotent, universality
of the Linnell skew field $\D_G$ of $k[G]$ gives
$\rk_{\D_G}U_0\ge\rk_k\eps(U_0)=s$~\cite[Corollary~1.3]{JZ}.

Apply the claim in the proof of~\cite[Theorem~7.1, arXiv p.~14]{OS}
to the entries of $U_0^{-1}$ with $H_i=W_i$ and $K_i$ as above.
It gives $W=W_m$ and $\xi\colon W\to\Z$ for which the matrix
$U=\Res^G_W U_0$ of right multiplication by $U_0$ in a left
$k[W]$-basis of coset representatives is invertible over both $\N_{\pm\xi}(W)$.

Invertibility persists for $\chi=L\xi+\psi$ with $\psi\colon W\to\Z$
fixed and $L\gg0$. Indeed, truncate each inverse to a matrix $C_\pm$ over $k[W]$
with $\supp(I-UC_\pm)\cup\supp(I-C_\pm U)\subseteq\{\pm\xi>0\}$.
These inequalities persist for $\chi$, and geometric series give the inverses.

Put $h=p^m$, $\beta_i=\alpha_i|_W/h$, where $\alpha_i(u_j)=\delta_{ij}$.
Then $\beta_i$ is integral and $u_i^h\in F_m$. If $c=\xi(u_2^h)=0$,
take $\psi=\beta_2$. Otherwise take $\psi=\beta_1$ and $L$ divisible by $|c|$.
Then $\chi(u_2^h)=1$ in the first case and
$\gcd(L\xi(u_1^h)+1,Lc)=1$ in the second. Thus $\chi(F_m)=\Z$.

Since $G=WF$, choose a Schreier transversal $(s_v)_{v\in W\backslash G}$
in $F$. Rewriting gives a basis of $F_m$ and $b=s[G:W]$ generators
$z_{v,y}=s_vys_{vy}^{-1}$, $y\in Y$. On these generators the rewrites
of $s_vR_i s_v^{-1}$ have Fox block $U$, since
\[
 \partial_yR_i=\sum_g c_g g\quad\Longrightarrow\quad
 U_{(v,i),(w,y)}=\sum_{vg=w}c_g s_v g s_w^{-1}.
\]
Nielsen moves give $\xx$ on $F_m$. Replacing each $z_{v,y}$ by
$z_{v,y}t^{-\chi(z_{v,y})}$ gives $\yy$ and preserves $U$.

Put $N=\ker\chi$. The quotients
$L_n=W/(N\cap\gamma_n(G))\hookrightarrow\Z\times G/\gamma_n(G)$
are torsion-free nilpotent and preserve $\chi$. It suffices to check
\eqref{identity} over each $L_n$, since these maps separate finite
subsets and each $\chi$-level of the support is finite.
Since $U$ remains invertible in both Novikov rings, its rows are
independent over $k[L_n]$. Clearing left denominators over the Ore
skew field of fractions gives $qv_{\yy}=dU$ with $0\ne q\in k[L_n]$
and $d\in k[L_n]^b$.

For each finite $p$-quotient $Q$ of $L_n$, use Lemma~\ref{crossed}
with $M=k[Q]^a$ and $\delta(\xx)$ the standard basis.
For $C=(\delta(y_i))_{i=1}^b\in\operatorname{Mat}_{b\times a}(k[Q])$ the Fox rule gives
\[
 V+UC=0,\qquad v_{\xx}+v_{\yy}C=0,\qquad
 qv_{\xx}=-qv_{\yy}C=-dUC=dV .
\]
Thus $qv_{\xx}=dV$ in $k[L_n]$ since $L_n$ is residually $p$.
Comparing lowest terms shows that both Novikov rings of $L_n$
are domains. Cancel $q$ to obtain~\eqref{identity}.
\end{proof}

\section{The kernel of the character}\label{kersec}

Put $N=\ker\chi$ and $z_n=t^nzt^{-n}$ for $z=x_j,y_i$, writing
$x_{j,n},y_{i,n}$ accordingly. For a matrix $A$ put
$S(A)=\bigcup_{i,j}\chi(\supp A_{ij})$.

\begin{lemma}\label{split}
There exist finite integer intervals $I\subseteq J$ such that
\[
 N=B*F(x_{j,n}\mid n\notin J),\qquad
 B=\la y_{i,n}\ (n\in I),\ x_{j,n}\ (n\in J)\ra .
\]
\end{lemma}

\begin{proof}
The $x_{j,n},y_{i,n}$ generate $N$. Put
$H=\la x_{j,n}\ (n\in\Z),\,y_{h,n}\ (n<0)\ra$.
In $\N_{-\chi}(W)$ truncate $e_iU^{-1}$ to $c\in k[W]^b$ with
$S(e_i-cU)\subseteq\Z_{<0}$. The Fox identity gives
\[
 y_i-1=(-cV,\ e_i-cU)(g-1)_{g\in(\xx,\yy)}^{\mathsf T}.
\]
Map $k[W]$ linearly to the permutation module $k[N/H]$ by
$ut^n\mapsto uH$ for $u\in N$. This kills $ut^n(t-1)$ and
$ut^n(z-1)$ whenever $z_n\in H$. Thus $y_i\in H$.
The two signs yield, for some $d\ge1$,
\[
 y_i\in\la x_{j,n}\ (n\in\Z),\ y_{h,n}\ (1\le\pm n\le d)\ra
 \qquad\text{for each sign}.
\]
Conjugating by $t^n$ and inducting on $|n|$ reduces the $y$-indices
to $I=[-d,d]$.

Write $A_\pm=U^{-1}V$ in $\N_{\pm\chi}(W)$ and choose $e\ge0$ with
$\pm S(A_\pm)\subseteq[-e,\infty)$. For any relation $w$ in the
remaining generators, expand the indexed letters in $W$. Every such
letter is preceded by a word representing an element of $N$. Hence
$S(v_{\yy})\subseteq I$ and~\eqref{identity} gives
\[
 S(v_{\xx})\subseteq (I+S(A_+))\cap(I+S(A_-))
 \subseteq J=[-d-e,d+e].
\]
In $k[W]=\bigoplus_n k[N]t^n$ we therefore have
\[
 (v_{\xx})_{x_j}=\sum_n(\partial_{j,n}w)t^n,\qquad
 \partial_{j,n}w=0\quad(n\notin J),
\]
where $\partial_{j,n}$ denotes differentiation with respect to
$x_{j,n}$ followed by evaluation in $k[N]$.

Suppose a nontrivial reduced word in the asserted free product maps
to $1$ in $N$. Minimize the number of letters outside $J$.
After cyclic reduction, rotation and inversion we may start with
$x=x_{j,n}$, $n\notin J$. Expand the $B$-syllables to obtain $w$.
Since $\partial_{j,n}w=0$, a second occurrence of $x^{\pm1}$ contributes
at $1\in N$. For $x$ the preceding prefix is a shorter relation.
For $x^{-1}$ the intervening word represents $1$, contradicting
minimality or reducedness.
\end{proof}

\begin{lemma}\label{normalizer}
Let $\lambda\colon W_i\to\Z$. If $1\ne C\le\ker\lambda$ is finitely
generated, then $N_{W_i}(C)\le\ker\lambda$.
\end{lemma}

\begin{proof}
Suppose $v\in N_{W_i}(C)$ and $\lambda(v)\ne0$.
Choose $j\ge i$ with $C\le W_j$, $c\in C\setminus W_{j+1}$,
and replace $v$ by a positive power in $W_j$.
For $s>v_p(\lambda(v))$ put $Q=\la T\mid T^{p^s}=1\ra$ and let
$w\in W_j$ act on $k[Q]$ by multiplication by $T^{\lambda(w)}$.
Choose $f\in\operatorname{Hom}(W_j,k)$ with $f(c)=1$.
Lifting its values on a basis of $F_j$ in Lemma~\ref{crossed} gives
$\delta\colon W_j\to k[Q]$ with $\eps\delta=f$. Thus $\delta(c)$ is a
unit. Since $\delta|_C$ is additive and
$\delta(v^lcv^{-l})=T^{l\lambda(v)}\delta(c)$,
\[
 p^{s-v_p(\lambda(v))}=\ord(T^{\lambda(v)})
 \le\dim_k\delta(C)\le\dim_k H_1(C;k).
\]
This contradicts finite generation of $C$.
\end{proof}

\begin{proof}[Proof of Theorem~\ref{para}]
The cyclic case is clear.
By Grushko's theorem applied to $B$ in Lemma~\ref{split},
$N=C_1*\cdots*C_h*F_*$ with $F_*$ free and the $C_i$ finitely
generated, noncyclic and freely indecomposable.
By Kurosh's theorem each automorphism maps $C_i$ into a conjugate of
some $C_j$. Applying this to the inverse gives equality by malnormality.
If $h>0$, then $t^q C_1 t^{-q}=u C_1u^{-1}$ for some $q>0$ and $u\in N$.
Hence $u^{-1}t^q\in N_W(C_1)$, contrary to Lemma~\ref{normalizer}.
Thus $N$ is free.

Put $\Lambda=\Q[T,T^{-1}]$ and $M=H_1(N;\Q)$, with $T[z]=[tzt^{-1}]$.
The classes of $x_j,y_i$ generate $M$ over $\Lambda$.
The $[x_j]$ are $\Lambda$-independent, since multiplying a relation
by a suitable power of $T$ shifts its indices outside $J$.
By~\eqref{sch} and $W=N\rtimes\la t\ra$,
$\dim_\Q M/(T-1)M=a-1$. The structure theorem over $\Lambda$ gives
\[
 a-1\le\rk_\Lambda M
 =\dim_\Q M/(T-1)M-\dim_\Q M^T
 =a-1-\dim_\Q M^T .
\]
Hence $M^T=0$. Since $H_1(N)$ is torsion-free,
\[
 H_2(W)\cong H_1(\Z;H_1(N))\cong H_1(N)^T=0,\qquad \cd_\Z W\le\cd_\Z N+1\le2.
\]
By transfer and restriction--corestriction, $[G:W]$ annihilates both
$H_2(G)$ and $H^j(G;E)$ for every $G$-module $E$ and $j>2$.
The indices obtained for $p=2,3$ are coprime.
\end{proof}

\section{Lower central quotients and central extensions}\label{consec}

\begin{lemma}\label{lower}
Let $H=F/R$, where $F$ is free of finite rank, $H_{\ab}\cong\Z^r$
and $H_2(H)=0$. Then for all $n\ge1$,
\[
 R\cap\gamma_n(F)=[R,{}_{n-1}F],\qquad
 H/\gamma_n(H)\cong F_r/\gamma_n(F_r).
\]
\end{lemma}

\begin{proof}
For $A\trianglelefteq F$ write $C_n(A)=[A,{}_{n-1}F]$. We use
$[A,\gamma_n(F)]\le C_{n+1}(A)$.
Hopf's formula identifies $R/[R,F]$ with a direct summand of $F_{\ab}$.
Choose a basis $X\sqcup Y$ of $F$ with $Y$ mapping to a basis of this summand. Put $B=\la Y\ra^F$.
Fix $X$ and send each $y\in Y$ to a lift in $R$ of its class in
$F_{\ab}$. This endomorphism $\psi$ induces an automorphism modulo every $\gamma_n(F)$.

We have $R=\psi(B)C_2(R)$ by construction. If $R=\psi(B)C_n(R)$, then
\[
 [R,F]=[\psi(B)C_n(R),\psi(F)\gamma_n(F)]
 \le\psi(B)C_{n+1}(R).
\]
Thus $R=\psi(B)C_{n+1}(R)$ and $\psi$ identifies the images of $B,R$
modulo each $\gamma_n(F)$. Similarly $\gamma_n(F)=\gamma_n(\la X\ra)C_n(B)$
by induction, so $B\cap\gamma_n(F)=C_n(B)$ by retraction. Hence
\[
 R\cap\gamma_n(F)=\psi(B\cap\gamma_n(F))C_n(R)=C_n(R).
 \qedhere
\]
\end{proof}

\begin{corollary}\label{absolute}
Every finitely generated parafree group is absolutely residually nilpotent.
If $V/\gamma_\omega(V)$ is finitely generated and parafree, then
$\gamma_\omega(V)=\gamma_{\omega+1}(V)$.
\end{corollary}

\begin{proof}
Let $E/A$ be finitely generated and parafree, with $[A,{}_cE]=1$.
For $x\in\gamma_\omega(E)\le A$, choose $\pi\colon F\to E$ with
$F$ free of finite rank, $E=\pi(F)A$ and $x\in\pi(\gamma_{c+1}(F))$.
Include all letters in a commutator expression for $x$.
For $R=\pi^{-1}(A)$, Theorem~\ref{para} and Lemma~\ref{lower} give
\[
 x\in\pi(R\cap\gamma_{c+1}(F))=\pi([R,{}_cF])\le[A,{}_cE]=1 .
\]
For $K=\gamma_\omega(V)$ this gives $\gamma_\omega(V/[V,K])=1$,
whence $K=[V,K]=\gamma_{\omega+1}(V)$.
\end{proof}

\begin{proof}[Proof of Corollary~\ref{criterion}]
Apply Theorem~\ref{para} and Lemma~\ref{lower}, since $H\le Q_m$
is residually nilpotent.

For $m>1$, Corollary~\ref{residual} gives
$\bigcap_{p\mid m}\ker(H\to G_{m_p})=1$. Suppose nontrivial
$A,B\trianglelefteq H$ satisfy $A\cap B=1$. Then $H$ is noncyclic.
Fix a prime $p$. Choose $U=P_i(H)$ and $a\in (A\cap U)\setminus P_{i+1}(H)$.
Since $U_{\ab}$ has no $p$-torsion, some $\lambda\colon U\to\Z$
satisfies $\lambda(a)\ne0$. Lemma~\ref{normalizer} applied to cyclic
subgroups gives $C_U(a)\cap\ker\lambda=1$. Thus $C_U(a)$ is cyclic.
But $[A,B]\le A\cap B=1$, so
$\la a\ra\times(B\cap U)\le C_U(a)$ with $B\cap U\ne1$,
a contradiction since $H$ is torsion-free. Thus one of the kernels is trivial.
\end{proof}

\smallskip
{\footnotesize\noindent\textbf{AI use statement.}
AI tools were used in drafting and revising the manuscript.\par}

\end{document}